\documentclass[11pt]{article}

\usepackage{amsmath,amsthm,amssymb,mathrsfs,amscd,amsthm,amscd,amsfonts,graphicx}
\usepackage[cmtip,all]{xy}

\usepackage{eucal}
\usepackage[T1]{fontenc}
\usepackage[utf8]{inputenc}
\usepackage{indentfirst,url,xypic}
\usepackage{lipsum}
\usepackage{faktor}
\usepackage[all]{xy}
\usepackage{url}
\usepackage[colorlinks,plainpages]{hyperref}
\usepackage{verbatim}
\usepackage{fancyvrb}
\usepackage{listings}
\usepackage{mathtools}
\usepackage{algorithm}
\usepackage[noend]{algorithmic}

\usepackage[colorlinks,plainpages]{hyperref}
\hypersetup{
	colorlinks=true,
	linkcolor=blue,
	filecolor=magenta,      
	urlcolor=cyan,
	citecolor=blue
}

\newtheorem{Definition}{ Definition}[section]
\newtheorem{Theorem}[Definition]{Theorem}
\newtheorem{Remark}[Definition]{Remark}

\newtheorem{Corollary}[Definition]{Corollary}

\newtheorem{Proof*}{Proof}

\newcommand{\Z}{{\mathbb Z}}
\newcommand{\R}{{\mathbb R}}

\newcommand{\Q}{{\mathbb Q}}

\newcommand{\fp}{\mathfrak{p}}
\newcommand{\fq}{\mathfrak{q}}

\DeclareMathAlphabet{\mathsc}{U}{rsfs}{m}{n}

\DeclareMathOperator{\Spec}{Spec}

\DeclareMathOperator{\Quot}{Quot}

\title{Using Semicontinuity for Hilbert-driven Gr\"obner Basis Computations}
\author{Gert-Martin Greuel and Gerhard Pfister}
\date{}

\begin{document}
\maketitle

\begin{center} Dedicated to Dorin Popescu 
\end{center} 

\begin{abstract}
We present a new algorithm for Gr\"obner basis computations of a homogeneous ideal $I$ in a  polynomial ring over a field K.
The algorithm provides a significant speed up if $K$ is the quotient field of a Noetherian integral domain $A$, when coefficient swell occurs. Given $I$, 
we compute first a Gr\"obner basis of the ideal $I(\fp)$ 
modulo some prime ideal $\fp$ of $A$ and the Hilbert function $HF_{I(\fp)}$. Using $HF_{I(\fp)}$ we apply a  modification of the usual Hilbert driven algorithm
over $K$ to get the speed up. Correctness 
of this algorithm follows from the semicontinuity of the Hilbert-function on $\Spec A$ at closed and non-closed points.
The most important special cases are perhaps $A=\Z$ resp. $A=k[t]$, $k$ any field and 
$t$ finitely many parameters, with $\fp$ given by a prime number resp. by a point in the parameter space.
An important fact is that we can choose  $\fp$ as an arbitrary prime ideal, not just a "lucky" or "random" one.  
The computer algebra system {\sc Singular} provides already the functionality to realize the algorithm  and we present several examples illustrating that the gain can be extremely large.
\end{abstract}

\addcontentsline{toc}{section}{Introduction}

\vspace{1.0cm}


\section{Hilbert-driven Algorithm}
  
 Let $R=\oplus_{\nu\ge 0} R_\nu$ be a graded ring, that is, a ring together with a direct sum decomposition as additive group, satisfying $R_\nu R_\mu \subset R_{\nu + \mu}$.
An $R$-module $M=\oplus_{\nu \ge 0} M_\nu$ is a graded $R$–module if $R_\nu M_\mu
 \subset M_{\nu+\mu}.$ Elements of $M_\nu$ are called homogeneous elements of degree $\nu$.
 A submodule $N \subset M$ is called a homogeneous submodule (or graded submodule) if it can be generated by homogeneous elements or, equivalently, 
if $ N = \sum_{\nu\ge 0}(N \cap M_\nu).$ Then
$M/N =\oplus_{\nu \ge 0} M_\nu / N_\nu$, 
$N_\nu =N \cap M_\nu$,
is again a graded $R$-module.
 
  Let $A$ be a Noetherian ring. Then  the polynomial ring $A[x]$, $x=(x_1,...,x_n)$,  is a Noetherian graded $A$-algebra with  $A[x]=\oplus_{\nu\ge 0} A[x]_\nu$ and 
  $$A[x]_\nu =\{f \in A[x] \mid f \text{ homogeneous, } \deg(f) = \nu \}$$ 
  being the $A$-module of homogeneous polynomials of degree 
 $\nu$.\footnote{For simplicity we assume that each variable has weight one. The method of this article can be however extended to positive integer weights $w_i$ of $x_i$ with certain computational precautions
 (see e.g. Remark after \cite[Theorem 5.2.6]{GP08}).} 
   $A[x]_\nu$ is a free $A$-module of rank $\binom{n+\nu-1}{n-1}$. If $I\subset A[x]$ is a homogneous ideal, then $A[x]/I$ is graded with homogeneous pieces  $A[x]_\nu/I_\nu$, 
  $I_\nu = A[x]_\nu \cap I$.

If $k$ is a field, then  $k[x]$ is a graded $k$-algebra.
If $M$ is a finitely generated graded $k[x]$-module, then 
$\dim_k (M_\nu)$ is finite and
the Hilbert function $H_M : \Z \to \Z$ of $I$ is defined by
$$H_M (\nu) := \dim_k (M_\nu).$$
In particular, if $I\subset k[x]$ is a homogeneous ideal, the Hilbert function of $k[x]/I$,
$$H_{k[x]/I} (\nu) = \dim_k (k[x]_\nu/ I_\nu)$$
is  of special  interest to us.

\begin{Remark}\label{rm.GBhilb}{\em
Let us explain briefly how the Hilbert function is used for Hilbert-driven Gr\"obner basis computations using the Buchberger algorithm.

Let  $I \subset k[x]$ be a graded  ideal given by a finite set of homogeneous polynomials $f_1, ..., f_k$.
We assume that the Hilbert function $H_{k[x]/I}$ is known. 
Moreover, let $>$  be a global monomial ordering on $k[x]$ (\cite[Definition 1.2.4]{GP08}) and
let $S$ be the set collecting the elements of the Gr\"obner basis of $I$, starting with $S=\{f_1,...,f_k\}$.
The pair-set $P \subset S \times S$ in the Buchberger algorithm (proceeding degree by degree, see \cite[ Algorithm 1.7.1]{GP08}) is ordered by increasing degree of the s-polynomials (\cite[Definition 1.6.9]{GP08}) of the pairs. Whenever the Buchberger algorithm
finds a new polynomial, say of degree $\nu$, which is added to the set $S$, the Hilbert function is used
to check whether $H_{K[x]/I}(\nu) = \dim_k(k[x]/\langle L(S)\rangle)_\nu$, with $\langle L(S)\rangle $ the ideal generated by the leading monomials (w.r.t. the given ordering $>$) of $S$.
If this condition
holds, the remaining elements of degree $\nu$ in $P$ are "useless" and cancelled. If not, the number of missing leading monomials is known. One can stop as soon as that many have been found, which gives an early-termination criterion and the result is a Gr\"obner basis of $I$. This algorithm is due to Traverso and the key reference is \cite{Tr96}.   
}
\end{Remark}

\begin{Remark}\label{rm.hilbmodule}{\em
The Hilbert-driven algorithm works also for   a graded  submodule $I \subset k[x]^p$ of the graded $k[x]$-module $ k[x]^p$, given by a finite set of homogeneous generators $f_1, ..., f_k$. The  global monomial ordering $>$ on $k[x]$ is then extended to $>_m$, a module ordering on $k[x]^p$, compatible with $>$ (cf. \cite[Definition 2.3.1]{GP08}).  Then the Buchberger algorithm \cite[Algorithm 2.3.8]{GP08} for modules, with s-polynomials as in  \cite[Section 2.3.6]{GP08}, is used to perform the algorithm as in the case of an ideal.}
\end{Remark}

The main drawback of this algorithm is the assumption that the Hilbert function $H_{k[x]/I}$ must be known in advance. If $I \subset k[x]$ is a complete intersection ideal its Hilbert function is known, but this is a very special  case (and even to check if $I$ is a complete intersection one needs a Gr\"obner basis computation).
 On the other hand, the Hilbert function satisfies 
$$H_{k[x]/I} = H_{k[x]/\langle L(I)\rangle}$$ 
and hence
$\dim_k(k[x]/\langle L(S)\rangle)_\nu$ is independent of the chosen monomial ordering (since the normal-form algorithm preserves homogeneity for any monomial ordering, see the proof of \cite[Theorem 5.2.6]{GP08}). This property leads to the main application of the Hilbert-driven algorithm. Namely  to compute $H_{k[x]/\langle L(I)\rangle}$ with an "easy" monomial ordering  (typically degrevlex, dp in {\sc Singular}) and then use it to compute a Gr\"obner basis of $I$ for a complicated ordering (typically lex, lp in {\sc Singular}, or a general elimination ordering).

\section{Using Semicontinuity}

Our method is different and gives a significant speed up of a Gr\"obner basis computation for any monomial ordering if $I\subset K[x]$ is a homogeneous ideal\footnote {The algorithm can be generalized to homogeneous submodules  $I\subset K[x]^p$ but we do not pursue this here.} and if $K$ is the quotient field of a Noetherian integral domain $A$. The  most important case is
$A=\Z$ with $K =\Q$. Another important case is
 $A=k[t]$, $t=(t_1,...,t_s)$,  $k$ any field, with 
$K$ the function field $k(t) =\Quot(A)$. In both cases coefficient swell typically occurs for any monomial ordering. This leads to long running times for a normal Gr\"obner basis computation, while the proposed method of this article usually speeds up the running time considerably (see the tables at the end of this paper).

To explain the method let $A$ be a Noetherian integral domain and $I\subset A[x]$ an ideal. For a prime ideal  $\fp$ of $A$ let 
$k(\fp) := A_\fp/\fp A_\fp = \Quot(A/\fp)$  
be the residue field of $\fp$. Note that $K:= \Quot (A)=k(\langle 0 \rangle) = A_{\langle 0 \rangle)}$.
Set
 $$
 \begin{array}{lll}
 I_\fp &:= &\text{ image of }
I\otimes_{A} k(\fp) \text { in }  
A[x] \otimes_{A} k(\fp) = k(\fp)[x],\\
I_0 &:=& I_{\langle 0 \rangle}= I\otimes_{A} k(\langle 0 \rangle)\subset K[x].
\end{array}
$$
The equality  $I_{\langle 0 \rangle}= I\otimes_{A} k(\langle 0 \rangle)$ follows since 
$k(\langle 0 \rangle)=A_{\langle 0 \rangle)}$
and since localizations are flat.
$I_\fp$ is called the {\em specialization} of $I$ at $\fp \in \Spec A$.

We choose an arbitrary $\fp \in \Spec A \setminus  \langle 0\rangle$ and specialize $I$ to $I_\fp \subset k(\fp)[x]$.
We compute the Hilbert function of $k(\fp)[x]/I_\fp$ (say, w.r.t. a monomial degree ordering) and use it to compute a Gr\"obner basis of  $I_0\subset K[x]$,
 similar to Remark \ref{rm.GBhilb}. 
 Although the Hilbert function $H_{k(\fp)[x]/I_\fp}$ need not coincide with $H_{K[x]/I_0}$, we can use it nevertheless to cancel useless pairs due to the  semicontinuity theorem (Theorem \ref{thm.sem}) below.
 The computation over  $k(\fp)$ is usually much faster compared to the computation over $K$. 
 
 For example, if $A=\Z$ and $\fp =\langle p\rangle$, $p$ a prime number, resp. $A=k[t]$ and $\fp = \langle t-p\rangle$, $p\in k^s$, then the computation is over $k(\fp)=\Z_p$ compared to $K=\Q$ resp. over $k(\fp)=k$ compared to $K=k(t)$.
 \\

Let $A$ be a ring. We say that  a function $d: \Spec A \to \R \cup \{\infty\}$
 is {\em (upper) semicontinuous} at $\fp$ if $\fp$ has a (Zariski) open neighbourhood $U \subset \Spec A$  such that  $d(\fq)  \leq  d(\fp) $ for all $\fq \in U$. If this holds for all $\fp\in \Spec A$ we say that $d$ is (upper) semicontinuous on $\Spec A$. We have
$$\begin{array}{lll}
d\text{ is  semicontinuous on } \Spec A \iff  \\
U_N:=\{\fp \in \Spec A| \ d(\fp) \leq N\} \text{ is open in } \Spec A  \text{ for } N=0,1,2,..., \infty.
\end{array}$$

The following semicontinuity statement should be well known (for a proof see \cite[Lemma 23]{GP26}).

\begin{Theorem}\label{thm.sem}
Let $A$ be a ring and $M$ a finitely presented  $A$-module. Then $\fp \mapsto \dim_{k(\fp)} M(\fp)$,
$M(\fp) = M\otimes_A k(\fp)$,
 is semicontinuous on  $\Spec A$. If, moreover, $M$ is flat over $A$, then $M$ is locally free and $ \dim_{k(\fp)} M(\fp)$ is locally constant on  $\Spec A$. Conversely, if $A$ is reduced and $\dim_{k(\fp)} M(\fp)$ locally constant on  $\Spec A$, then $M$ is locally free.
\end {Theorem}

We need only the first part of the Lemma. 
It follows that $\dim_{k(\fp)} M(\fp)$ is generically constant. More precisely,
 if $N_{min}$ is the minimal value of $\dim_{k(\fp)} M(\fp)$ for $\fp \in \Spec A$, then 
the set 
$$U_{min}=\{\fp \in \Spec A| \ \dim_{k(\fp)} M(\fp) = N_{min}\}$$
 is open and dense in $\Spec A$.
 Prime ideals in $U_{min}$ are called {\em generic}.

\begin{Corollary} \label{cor.sem}
Let $A$ be a Noetherian and $I\subset A[x]$ a homogeneous ideal. For 
any $\fp \in \Spec A$ there exists an open neighbourhood $U$ of $\fp$ in $\Spec A$ such that
for all $\fq \in U$
$$H_{k(\fp)[x]/I_\fp} \ge H_{k(\fq)[x]/I_\fq}.$$
In particular, for all $\fp \in \Spec A$
$$H_{k(\fp)[x]/I_\fp} \ge H_{K[x]/I_0}.$$
Moreover, if $\fp$ is generic (i.e. $\fp \in U_{min}$), then $H_{k(\fp)[x]/I_\fp} = H_{K[x]/I_0}.$
\end{Corollary}

\begin{proof} Set $M= A[x]/I$ and  
$M_\nu= A[x]_\nu/I_\nu$.
Then 
$M(\fp) = M\otimes_A k(\fp) =k(\fp)[x]/I_\fp$ 
and $M_\nu(\fp)  = (A[x]_\nu/I_\nu) \otimes_A k(\fp) =
k(\fp)[x]_\nu/I_{\fp,\nu}$. Fix $\fp \in \Spec A$. By Theorem \ref{thm.sem}
there exists for every $\nu \ge 0$ a neighbourhood $U_\nu$ such that 
$\dim_{k(\fp)}k(\fp)[x]_\nu/I_{\fp,\nu} \ge \dim_{k(\fq)}k(\fq)[x]_\nu/I_{\fq,\nu}$ 
for all $\fq \in U_\nu$.
To see that  we can find a common neighbourhood $U$ for all $\nu$, we us the Hilbert polynomial 
$P_{M(\fp)}(t) \in \Q[t]$
of the graded module $M(\fp)$ (see \cite[Definition 5.1.4 and Corollary 5.1.5]{GP08}),
$$P_{M(\fp)}(n)=\sum_{\nu=0}^{s-1}a_\nu(\fp)\binom{n}{\nu},$$
with $a_\nu(\fp) \in \Z$, $a_{s-1}(\fp) > 0$. By (\cite[Corollary 5.1.5]{GP08}) it satisfies $P_{M(\fp)}(n) = H_{M(\fp)}(n)$  for $n$ sufficiently big and $s=\dim k(\fp)[x]/I_\fp$ by \cite[Theorem 5.3. 7]{GP08}. 
It follows that $P_{M(\fp)}$ is already determined by its values at $0,1,...,s-1$ (the polynomials $\binom{t}{0},...,\binom{t}{s-1}$ are a basis of $\Q[t]_{\le s-1}$ since $\binom{t}{k}$ has degree $k$). Hence $H_{M(\fp)}$ is already determined by $H_{M(\fp)}(\nu)$ for finitely many $\nu$. The intersection $U$ of the corresponding finitely many $U_\nu$ satisfies then 
$H_{k(\fp)[x]/I_\fp}(\nu) \ge H_{k(\fq)[x]/I_\fq}(\nu)$
for all $\fq \in U$ and all $\nu \ge 0$ as claimed.

As the generic point $\langle 0 \rangle \in \Spec A$ is contained in the neighbourhood of every point $\fp$ the second inequality is a special case of the first. The last statement follows again from the semicontinuity.
\end{proof}

We mention that the second inequality can be proved more elementary if $A$ is a principal ideal domain. Then $A[x]_\nu$ is a finite free $A$-module, 
$\dim_KK[x]_\nu = \dim_{k(\fp)}k(\fp)[x]_\nu$ and the inequality $\dim_K I_{0,\nu} \ge \dim_{k(\fp)}I_{\fp,\nu}$ can be seen as follows. The $A$-module $I_\nu$ is finite and torsion free, hence free of rank 
$\dim_K I_\nu\otimes_Ak(\langle 0 \rangle) 
= \dim_{k(\fp)} I_\nu \otimes_Ak(\fp) \ge  
\dim_{k(\fp)} I_{\fp,\nu}$.  The claim follows since 
$I_{0,\nu}=I_\nu\otimes_Ak(\langle 0 \rangle)$. 
For $A=\Z$ this was proved by Arnold in \cite[Theorem 5.3]{Ar03} and used to derive a modular algorithm for Gröbner basis computations of polynomial ideals over $\Q$. A similar modular algorithm for standard basis in power series rings was proved in \cite{Pf07}.\\

A similar (but deeper) semicontinuity theorem for ideals in  power series rings from \cite{GP20} was used in \cite{GPS} to significantly improve standard basis computations of 0-dimensional ideals in  power series rings or in localizations of polynomial rings.
 

\section{The New Algorithm} \label{sec.3}

Let $A$ be a Noetherian integral domain, $I\subset A[x]$  an ideal given by a finite set $S$ of polynomials in $A[x]$, and   $>$ a global ordering on Mon$(x)$, the set of monomials  in $x =(x_1,...,x_n)$. 
Let $K=\Quot(A)$,  and for a maximal ideal 
$\fp \subset A$ we have $k(\fp) = A/\fp$. The images in $k(\fp)[x]$ of the elements in $S$ generate the specialization $I_\fp \subset k(\fp)[x]$. For the prime ideal $\langle 0\rangle$ we get $I_0 = S \cdot K[x]$, the ideal generated by $S$ in $K[x]$.

\medskip

\begin{algorithm}[H]
\caption{Hilbert driven Gr\"obner}
\label{alg}
\begin{tabular}{lll}
 INPUT: & $S=\{f_1,\ldots,f_s\}\subset A[x]$ a finite set of homogeneous polynomials\\
 OUTPUT: & $G\subset A[x]$ a Gr\"obner basis w.r.t. $>$ for the ideal $I_0 \subset K[x]$. 
\end{tabular}
\begin{algorithmic}[1]
\STATE Choose a maximal ideal $\fp$ in $A$ and  an arbitrary  global ordering $>'$ on Mon$(x)$. 
\STATE Compute a  Gr\"obner $G_\fp$ basis w.r.t. $>'$ of the ideal $I_\fp$.
\STATE Use $G_\fp$ to compute the Hilbert function $H_{k(\fp)[x]/I_\fp}$. 
\STATE $P:=\{(f_i,f_j), i<j\}$ (the pair set)
\STATE update $P$ using the criteria and sort it by increasing degree of the spoly of the pair.
\WHILE{$P\neq\emptyset$}
\STATE  $ p:=(f,g)$ the first element in $P$, $P:=P\setminus \{p\}$
\STATE compute the normal form $h$ of the spoly of $p$ with respect to $S$
\IF{$h\neq 0$}
\STATE $P:=P\cup \{(h,f), f\in S\}$
\STATE  update $P$ using the criteria and sort it by increasing degree of the spoly of the pair.
\IF{dim$_K(K[x]/L(S))_d=H_{k(\fp)[x]/I_\fp}(d)$}
\STATE cancel the elements of degree $d$ in $P$
\ENDIF
\STATE $S:=S\cup\{h\}$
\ENDIF
\ENDWHILE
\RETURN  $S$.
\end{algorithmic}
\end{algorithm}

\begin{Remark}{\em
The criteria in the algorithm refer to Buchberger's criteria. There is no need to choose a different ordering $>'$ in step 2, we may just use the given ordering $>$. However we are free to choose $>'$ if the computation of $G_\fp$ w.r.t. $>'$ is faster than w.r.t. $>$. From step 4 on we use $>$. \\
We mention once more that the algorithm is correct for any choice of $\fp$ in step 1, but maybe not all useless pairs\footnote{A pair in $P$ is useless if it will be reduced to 0 in further steps of the algorithm.} in step 13 will be deleted. If $\fp$ is generic then the algorithm is most effective, as all useless pairs in step 13 will be deleted. By Corollary \ref{cor.sem} almost all $\fp$ are generic, which means that in practice for a random choice of $\fp$  no useless pair is missed.
}
\end{Remark}

\begin{Theorem}\label{thm.alg}
The Algorithm \ref{alg} terminates and is correct.
\end{Theorem}

\begin{proof}
Recall that Hilbert function satisfies 
$H_{k(\fp)[x]/I_\fp} = H_{k(\fp)[x]/\langle L(I_\fp)\rangle}$ 
and hence
$\dim_k(k[x]/\langle L(S)\rangle)_\nu$ is independent of the chosen global monomial ordering (\cite[Theorem 5.2.6]{GP08}).  Thus the choice of the ordering $>'$ in step 2. does not affect termination and correctness of the algorithm.

The difference between Algorithm 1 and the usual Buchberger algorithm is that we delete elements of degree $p$ in $P$ in step 13. We are allowed to delete them since 
$H_{k(\fp)[x]/I_\fp}(d)\ge H_{K[x]/I}(d)$ by Corollary \ref{cor.sem} and  $H_{K[x]/I}(d)=\dim_K(K[x]/L(I))_d$, implies that we have computed already a basis of the leading monomials of a Gröbner  basis of $I$ in degree d. This proves that Algorithm 1 is correct. Termination is clear, since it terminates if steps 12 and 13 are omitted.
\end {proof}

The algorithm can be used also for non-homogeneous 
ideals $I \subset k[x]$ by the following steps: Homogenize $I$ w.r.t. an extra variable $t$ and get a homogeneous ideal $I^h \subset k[t,x]$. Use Algorithm \ref{alg} to compute a Gr\"obner basis $G^h$ of $I^h$. 
Dehomogenize the elements of $G^h$ and get a 
Gr\"obner basis $G$. For timings see Remark \ref{rem.time} and  the  inhomogeneous ideals of example 1., 2., and 3. in Figure \ref{fig:2}.

\section {Examples}
The following examples demonstrate the effect of Algorithm \ref{alg}. We show the  {\sc Singular} (\cite{DGPS}) code for the examples, list then the examples of ideals to be computed, and finally give a table of timings.

\begin{Remark} \label{rem.time}{\em
As with any Gröbner base algorithm, there are examples where Algorithm 1 offers no speedup compared to Buchberger's original algorithm.\\
However, we only compute one additional Gröbner basis over $k(\fp)$ (e.g., over $Z_p$ or $k$),
which is generally significantly faster than the computation over $K$ (the computation of the Hilbert function can be neglected). This means that even if no useless pairs are found in steps 12
and 13 of Algorithm 1, the computation time is at most twice as long as with the original algorithm.
However, the  examples  demonstrate that the gain can be extremely large.

In the non-homogeneous case we cannot expect the same advantage, since homogenization produces an extra variable,
with usually larger  computation time. However, as the examples in Figure \ref{fig:2} show
that even in this case the profit can be extreme. For example, the timing for the classical example cyclic(n) with $n=7$ reduces from 179.428 seconds to 10 seconds.\\
}
\end{Remark}

In the following examples we deal with homogeneous ideals (Example $1...8$) or inhomogeneous ideals (Example $1...3$)
$I\subset A[x]$ with $A$ being
(a) $\Z$ or (b) $\Z[t]$.
We want to compute a Gröbner basis (GB)
of $I_0$ in (a) $\Q[x]$ or (b) $\Q(t)[x]$.

(a) We can choose an arbitrary prime number $p$ (i.e. $\fp =\langle p\rangle$). Following tradition we choose $p=32003$, which is very likely to be generic (see remark after Theorem \ref{thm.sem}). We compute a GB of the specialization $I_p\in \Z_p[x]$ and its Hilbert function,  which is used to compute a GB of $I_0 \in \Q[x]$ with Algorithm 1.

(b) We can choose an arbitrary number $a\in \Q$ (i.e. $\fp =\langle t-a\rangle$) (we choose a=1, as the choice does not matter much). In addition we choose an arbitrary prime number $p$ and
compute a GB of the specialization $I_{a,p}\in \Z_p[x]$.  This does not affect the correctness of our algorithm due to Theorem \ref{thm.sem}.
The Hilbert function of $I_{a,p}$ is used to compute a GB of $I_0 \in \Q(t)[x]$ with Algorithm 1.\\

The first 4 examples are computed over $\Q$ and $F_p$. 
 
 \begin{enumerate}
 \item  
 \begin{verbatim}
LIB"random.lib";
ring r0=0,(x,y,z,w),dp;
ideal i=randomid(maxideal(2)+maxideal(3)+maxideal(4),5,99);
ring r=32003,(x,y,z,w,t),dp;
ideal i=imap(r0,i);
i=homog(i,t);   //homogenezation
ideal J=std(i);
bigintvec iv=hilb(J,1);
ring R = 0, (x,y,z,w,t),dp;
ideal i=imap(r,i);
ideal J=std(i,iv);
\end{verbatim}

\item 
 \begin{verbatim}
ring r=32003,(w,x,y,z),dp;
ideal i=
1x3+1y4+2xz3+1z5+32000x4y2+2z6+3z7,
1xz3+32001x4y2+1z6+2z7,
9x3z2+18x2z5+31998z7+12x4y2z2+42x2z6+40x3y2z4+7z9+24x3y2z5,
31999y3z3+31991x6y+32x3y5+32001x4yz3,
12xy3z2+6x5yz2+24y3z5+20x4yz4+56y3z6+12x4yz5;
i=i^2;
i=homog(i,w);
ideal J=std(i);
bigintvec iv=hilb(J,1);
ring R = 0, (w,x,y,z), dp;
ideal i=imap(r,i);
ideal J=std(i,iv);
\end{verbatim}

\item 
 \begin{verbatim}
LIB"polylib.lib";
int n = 7; 
ring r = 32003,(x(1..n)),dp;
ideal i = cyclic(n);
ring s = 32003, (x(1..n),t), dp;
ideal i = imap(r,i);
i = homog(i,t);
ideal J=std(i);
bigintvec iv=hilb(J,1);
ring R = 0,(x(1..n)),dp;
ideal i = cyclic(n);
ring S = 0, (x(1..n),t), dp;
ideal i = imap(R,i);
i = homog(i,t);
ideal J=std(i,iv);
\end{verbatim}

\item 
 \begin{verbatim}
ring r = 32003, (x,y,z,w), dp;
int a = 10;
poly f = 12345*xyz*(x+y+z)^2 +678913*(x+y+z)^3 +135*x^a+543*y^a+19786*z^a;
f=homog(f,w);
ideal i = jacob(f);
ideal J=std(i);
bigintvec iv=hilb(J,1);
ring R = 0, (x,y,z,w), dp;
poly f = 12345*xyz*(x+y+z)^2 +678913*(x+y+z)^3 +135*x^a+543*y^a+19786*z^a;
f=homog(f,w);
ideal i = jacob(f);
ideal J=std(i,iv);
\end{verbatim}
\end{enumerate}
 
In the following 4 examples the ring 
has a parameter $t$ and we want to compute the ideals in $\Q(t)[x,y,z,w]$. We set the parameter to $t=1$ to compute the  Hilbert function in $F_{32003} [y,x,z,w]$.
\begin{enumerate}
 \item [5.]
\begin{verbatim} 
ring R = (0,t),(x,y,z,w),dp;
poly F = y4+(t2)*x4y4+x9+x6y3+(2t)*x2y4+x3y3z3+x5y4+z10;
F=homog(F,w);
poly F1 = subst(F,t,1); //setting t=1
ring r = 32003,(x,y,z,w),dp;
poly F = imap(R,F1);
ideal I = jacob(F);
ideal J = std(I);
bigintvec iv=hilb(J,1);
setring R;
ideal I=jacob(F);
ideal J=std(I,iv);
\end{verbatim} 
\item [6.]
\begin{verbatim}
LIB "random.lib";
ring R = (0,t),(x,y,z,w),dp;
ideal I=randomid(maxideal(6)+t*maxideal(6),5,99);
ideal I1=subst(I,t,1);
ring r = 32003,(x,y,z,w),dp;
ideal i=imap(R,I1);
ideal J = std(i);
bigintvec iv=hilb(J,1);
setring R;
ideal J=std(I,iv);
\end{verbatim}
\item [7.]
\begin{verbatim}
ring R = (0,t),(x,y,z,w),dp;
poly F = xyz*(x+y+z)^2*w2+(x+y+z)^3*w4+t*(x7+y7+z7);
poly F1 = subst(F,t,1); //setting t=1
ring r = 32003,(x,y,z,w),dp;
poly F = imap(R,F1);
ideal i = jacob(F);
ideal J = std(i);
bigintvec iv=hilb(J,1);
setring R;
ideal i=jacob(F);
ideal J=std(i,iv);
\end{verbatim}
\item [8.]
\begin{verbatim}
ring R = (0,t),(x,y,z,w),dp;
poly F = x7yw2+x3y5w2+x2y7w+2x6yw3+xy3z2w4+x8w2+xy5w4+t*y8w2+t^2*z10;
poly F1 = subst(F,t,1); //setting t=1
ring r = 32003,(x,y,z,w),dp;
poly F = imap(R,F1);
ideal i = jacob(F);
ideal J = std(i);
bigintvec iv=hilb(J,1);
setring R;
ideal i=jacob(F);
ideal J=std(i,iv);
\end{verbatim}
\end{enumerate}

\noindent{\large {\bf Timings} }\\
The examples were computed on a MacBookPro with Apple M3 Pro, the times are in seconds.
{\tt modStd} is the modular standard basis algorithm in {\sc Singular}, it is not implemented for rings with parameters.
\begin{figure}[ht]
\begin{center}
\[
\begin{array}{| c | r | r | r | r |} \hline
Ex. & \text{Alg. \ref{alg}} &  \text{{\tt std} without hilb} &{\tt modStd }\\ \hline
1 & 353 & 3.072 &505\\
2 & 100 &304  & 191\\ 
3 & 10 &197 & 97\\
4 & 146 &1.007 &3.250\\ \hline
5 & 20.526 &44.493&--\\ 
6 & 30 &  126  &--\\ 
7 & 38 &292&--\\ 
8 & 17.787 &38.865 &--\\ \hline
\end{array}
\]
\begin{quote}
\caption{Table of homogeneous examples} \label{fig:2}
\end{quote}
\end{center}
\end{figure}

\begin{figure}[ht]
\begin{center}
\[
\begin{array}{| c | r | r | r | r |} \hline
Ex. & \text{Alg. \ref{alg}} &  \text{{\tt std} without hilb}\\ \hline
1 & 353 & 2.305\\
2 & 100 & 54.294\\ 
3 & 10 &179.428\\ \hline
\end{array}
\]
\begin{quote}
\caption{Table of inhomogeneous examples} \label{fig:2}
\end{quote}
\end{center}
\end{figure}

\pagebreak


\noindent Department of Mathematics, RPTU Kaiserslautern, 
Erwin-Schrödinger-Str., 
67663 Kaiserslautern, Germany  \\
E-mail : {\tt greuel@mathematik.uni-kl.de}, \ 
{\tt pfister@mathematik.uni-kl.de}
\end{document}